\documentclass[11pt]{amsart}
\usepackage[T1]{fontenc}
\usepackage{lmodern}
\usepackage[margin=1in]{geometry}
\usepackage{amsmath,amssymb,amsthm,mathtools,color}
\usepackage[hidelinks,colorlinks=true,linkcolor=blue,citecolor=blue,urlcolor=blue,pagebackref=true]{hyperref}
\allowdisplaybreaks[2]
\numberwithin{equation}{section}
\newtheorem{theorem}{Theorem}[section]
\newtheorem{lemma}[theorem]{Lemma}
\newtheorem{proposition}[theorem]{Proposition}
\theoremstyle{remark}

\newcommand{\tr}{\operatorname{tr}}

\newcommand{\ddc}{\sqrt{-1}\partial\bar\partial}
\newcommand{\norm}[1]{\left\lVert #1\right\rVert}

\newcommand{\calF}{\mathcal F}
\newcommand{\Rea}{\operatorname{Re}}
\newcommand{\pos}[1]{\left(#1\right)_+}
\newcommand{\step}[2]{\par\smallskip\noindent\textbf{Step #1.} \emph{#2}\par\nobreak\smallskip}
\newcommand{\proofcase}[2]{\par\smallskip\noindent\textbf{Case #1.} #2\par\nobreak\smallskip}
\newenvironment{aiuse}
{\par\medskip\noindent\textbf{Use of AI tools.}\enspace\ignorespaces}
  {\par\medskip}

\title[Global H\"older estimates on Hermitian manifolds]{Global $C^{2,\alpha}$ estimates for complex $k$-Hessian equations on compact Hermitian manifolds}
\subjclass[2020]{35J60, 35B65, 32W20, 53C55}
\keywords{Complex Hessian equation, Hermitian manifold, H\"older estimate, parabolic maximum principle}
\author[X. Jin]{Xishen Jin}
\address{\textnormal{Xishen Jin}, Department of Mathematics, 
  Renmin University of China, 59 ZhongGuanCun Street, Beijing 100872, China}
\email{\href{mailto:jinxishen@ruc.edu.cn}{jinxishen@ruc.edu.cn}}

\author[J. Liu]{Jiawei Liu}
\address{\textnormal{Jiawei Liu}, School of Mathematics and Statistics,
  Nanjing University of Science \& Technology,
  200 Xiaolingwei Street, Nanjing 210094, China}
\email{\href{mailto:jiawei.liu@njust.edu.cn}{jiawei.liu@njust.edu.cn}}

\author[X. Zhang]{Xi Zhang}
\address{\textnormal{Xi Zhang}, School of Mathematics and Statistics,
  Nanjing University of Science \& Technology,
  200 Xiaolingwei Street, Nanjing 210094, China}
\email{\href{mailto:mathzx@njust.edu.cn}{mathzx@njust.edu.cn}}
\begin{document}
\begin{abstract}
We prove a global $C^{2,\alpha}$ estimate for the complex $k$-Hessian equation on compact Hermitian manifolds, where $0<\alpha<1$. The estimate depends only on the $C^\alpha$ norm of the logarithmic density and the fixed data. 
\end{abstract}
\maketitle
\section{Introduction}

Let $(M^n,\chi)$ be a connected compact Hermitian manifold without boundary. Fix an integer $1\leq k\leq n$ and a smooth real $(1,1)$-form $\omega$. We assume that the eigenvalues of $\omega$ with respect to $\chi$ belong to the G\aa rding cone
\[
 \Gamma_k=\{\lambda\in\mathbb R^n:\sigma_j(\lambda)>0,\ 1\leq j\leq k\},
\]
where $\sigma_j$ is the $j$-th elementary symmetric polynomial. For a real function $u$, put $\omega_u=\omega+\ddc u$. We study the equation
\begin{equation}\label{eq:main}
 \omega_u^k\wedge\chi^{n-k}=e^{G+b}\chi^n,
 \qquad \lambda_\chi(\omega_u)\in\Gamma_k,
 \qquad \sup_M u=0,
\end{equation}
where $0<\alpha<1$, $G\in C^\alpha(M)$ and $b\in\mathbb R$ is an unknown constant.

While $k=1$, \eqref{eq:main} is the Poisson equation, and the complex Monge--Amp\`ere equation while $k=n$. For smooth positive densities $G$, the complex Monge--Amp\`ere equation was solved by Yau \cite{Yau} on compact K\"ahler manifolds and by Tosatti--Weinkove \cite{TW} on compact Hermitian manifolds (up to a constant factor on the right-hand side). For the complex Hessian equation on compact K\"ahler manifolds, Hou--Ma--Wu \cite{HMW} obtained a second-order estimate in terms of the gradient. The existence of solutions was then proved by Dinew--Ko\l odziej \cite{DK}. On compact Hermitian manifolds, general results for fully nonlinear elliptic and parabolic equations were established by Sz\'ekelyhidi \cite{Szekelyhidi} and Phong--T\^o \cite{PT}, respectively.

For equations with a H\"older continuous right-hand side, it is important to obtain estimates which do not depend on derivatives of the density. Tosatti--Wang--Weinkove--Yang \cite{TWWY} obtained $C^{2,\beta}$ estimates for several equations in complex geometry, assuming bounds for the solution and its Laplacian. Chu \cite{Chu} improved the H\"older exponent to the optimal one. In our setting, we write $\Delta_\chi u=\tr_\chi(\ddc u)$. In view of these results and the $C^0$ estimate, it suffices to prove
\[
 \max_M\Delta_\chi u\leq C,
\]
where $C$ depends only on the fixed data and $\norm{G}_{C^\alpha(M)}$.

For the complex Monge--Amp\`ere equation on a compact K\"ahler manifold, Chen--Cheng \cite{CC} obtained a gradient estimate under a square-Dini condition. They also asked whether a positive $C^\alpha$ density is sufficient for a global $C^{2,\alpha}$ estimate. Recently, Li--Wang--Zheng \cite{LWZ} gave an affirmative answer to this question. Xu \cite{XuGlobal} obtained the corresponding result for the complex $k$-Hessian equation on compact K\"ahler manifolds. In both papers, an auxiliary parabolic equation is used to obtain the second-order estimate. Their integral estimates use the K\"ahler condition. In this paper, we consider the Hermitian case and prove the following result.

\begin{theorem}\label{thm:main}
Let $(M^n,\chi)$ and $\omega$ be as above. Let $1\leq k\leq n$ and $0<\alpha<1$. For every $G\in C^\alpha(M)$, there is a unique pair $(u,b)\in C^{2,\alpha}(M)\times\mathbb R$ solving \eqref{eq:main}. Moreover,
\begin{equation}\label{eq:main-est}
 \norm{u}_{C^{2,\alpha}(M)}+|b|
 \leq C(M,\chi,\omega,k,\alpha,\norm{G}_{C^\alpha(M)}).
\end{equation}
\end{theorem}

We explain the main ideas of the proof. Let $G_j\in C^\infty(M)$ be a sequence of functions converging to $G$ and 
\[\norm{G_j}_{C^\alpha(M)}.\]
Let $u_j$ be a sequence of smooth solutions of \eqref{eq:main} with densities $G_j$. Suppose that
\[
 K_j=1+\max_M\tr_\chi\omega_{u_j}\longrightarrow\infty.
\]
Set $P_j=1+\norm{\partial u_j}_\infty^2$. By the H\"older estimate of Xu \cite{XuHolder} and Lemma~\ref{lem:interpolation} below, we have
\[
 r_j:=\frac{P_j}{K_j}\longrightarrow0.
\]

Let $\psi_j$ be the solution of the auxiliary parabolic equation in \eqref{eq:flow} with initial value $u_j$. We prove that $\psi_j$ exists on $[0,T_j]$, where $T_j=r_j^\nu$ with
\[
 a=1+\frac\alpha2,\qquad a^{-1}<\nu<1.
\]
Moreover, we obtain
\[
 \max_M\tr_\chi\omega_{\psi_j(t)}\leq CK_j,\qquad
 \max_M\tr_\chi\omega_{\psi_j(T_j)}\leq CP_j(1+T_j^{-1}).
\]
Since $r_j\to0$ and $\nu<1$, we have
\[
 K_j^{-1}\max_M\tr_\chi\omega_{\psi_j(T_j)}\leq C(r_j+r_j^{1-\nu})\longrightarrow0.
\]
On the other hand, let $Z_j$ be the weighted largest eigenvalue defined in \eqref{eq:weight}. We have \[C^{-1}\tr_\chi\omega_{\psi_j}\leq Z_j\leq C\tr_\chi\omega_{\psi_j}.\] Using the strict concavity estimate of Xu \cite[Lemma~6.1]{XuGlobal}, we compare $Z_j$ at times $t$ and $2t$. By Lemma~\ref{lem:dyadic} and a summation over dyadic times, we obtain
\[
 \left(\frac{\max_M Z_j(0)}{K_j}\right)^p
 \leq\left(\frac{\max_M Z_j(T_j)}{K_j}\right)^p+o(1)
\]
for some fixed $p>0$. The left-hand side is bounded below by a positive constant, while the right-hand side tends to zero. This gives a contradiction.

In the K\"ahler case, our argument gives a now and shorter proof of the global estimates in \cite{LWZ,XuGlobal}. In particular, we do not use a separate gradient estimate, weighted Sobolev inequalities, parabolic energy estimates, Moser iteration or the restart procedure.

The paper is organized as follows. In Section 2, we give some preliminary estimates. In Section 3, we prove a parabolic estimate in terms of the gradient bound. In Section 4, we study the auxiliary parabolic equation on a short time interval. In Section 5, we prove the second-order estimate. Finally, in Section 6, we complete the proof of Theorem~\ref{thm:main}.

\begin{aiuse}
We formulated the problem, identified its motivation, and developed the
initial proof strategy without AI assistance. We used ChatGPT
to check steps in the proofs, find related
work, and suggest improvements to the exposition. We take full
responsibility for the mathematical arguments, the references, and the
final text.
\end{aiuse}

\section{Preliminary estimates}

For a real function $v$, let $A_v$ denote the $\chi$-Hermitian endomorphism associated with $\omega_v$. We set
\[
 S_k(A)=\binom nk^{-1}\sigma_k(\lambda(A)),\qquad F(A)=\log S_k(A).
\]
Thus, \eqref{eq:main} is equivalent to $F(A_u)=G+b$. All norms of tensors below are taken with respect to $\chi$. We use $\Gamma_k$ also for the cone of Hermitian matrices with eigenvalues in $\Gamma_k$.

We first bound $b$. Let $x_1,x_2$ be a maximum point and a minimum point of $u$, respectively. By the monotonicity of $F$,
\[
 b\leq F(A_0(x_1))-G(x_1),\qquad b\geq F(A_0(x_2))-G(x_2).
\]
Hence, we have
\begin{equation}\label{eq:b}
 \inf_M(F(A_0)-G)\leq b\leq\sup_M(F(A_0)-G).
\end{equation}
We may therefore absorb $b$ into $G$ when proving the a priori estimates. 

In Sections 2--5, we fix a constant $B>0$ and consider
smooth admissible solutions of
\begin{equation}\label{eq:ell}
 F(A_u)=G,\qquad \sup_Mu=0,\qquad
 \norm{G}_{C^\alpha(M)}\leq B.
\end{equation}
Here, $G$ is allowed to vary.
All the estimates below are uniform for such $G$. Throughout the paper, $c$ and $C$ denote positive constants which may vary from line to line. Unless otherwise stated, they depend only on $(M,\chi),\omega,k,\alpha$ and $B$. We assume $2\leq k\leq n$ until the proof of Theorem~\ref{thm:main}.

\subsection{Algebraic inequalities}

At a diagonal Hermitian matrix $A\in\Gamma_k$, with eigenvalues $\lambda_1\geq\cdots\geq\lambda_n$, we write
\[
 S=\tr A,\qquad a_i=F^{i\bar i}(A)=\frac{\sigma_{k-1}(\lambda|i)}{\sigma_k(\lambda)},\qquad
 \calF=\sum_i a_i.
\]
Here, $\lambda|i$ denotes the vector obtained by omitting the $i$-th entry of $\lambda$. We have $a_i>0$ and $a_1\leq\cdots\leq a_n$ by ellipticity and concavity of $F$.

\begin{lemma}\label{lem:alg}
If $A\in\Gamma_k$, $k\geq2$, then
\begin{equation}\label{eq:alg}
 |A|<S,\qquad S/n\leq\lambda_1\leq S,\qquad
 a_i\geq S^{-1},\qquad \sum_i a_i\lambda_i=k.
\end{equation}
Moreover, there is a constant $\delta>0$, depending only on $\omega$ and $\chi$, such that at every point of $M$,
\begin{equation}\label{eq:margin}
 F^{i\bar j}(A)\omega_{i\bar j}\geq\delta\calF
\end{equation}
for every $A\in\Gamma_k$. In \eqref{eq:margin}, we use a $\chi$-unitary frame.
\end{lemma}
\begin{proof}
Since $A\in\Gamma_2$, we have
\[
 S>0,\qquad |A|^2=S^2-2\sigma_2(A)<S^2.
\]
It follows that $|A|<S$ and $S/n\leq\lambda_1\leq S$. By the $k$-degree homogeneity of $S_k$,
\[
 \sum_i a_i\lambda_i=DF(A)[A]=\frac{DS_k(A)[A]}{S_k(A)}=k.
\]

Let $E_{ii}$ be the diagonal matrix whose only nonzero entry is $1$ in position $(i,i)$. For $0\leq t<a_i^{-1}$, we have
\[
 \sigma_k(A-tE_{ii})=\sigma_k(A)-t\sigma_{k-1}(\lambda|i)=\sigma_k(A)(1-ta_i)>0.
\]
Since $\Gamma_k$ is a connected component of $\{\sigma_k>0\}$, we have $A-tE_{ii}\in\Gamma_k$. Thus, \[\sigma_1(A-tE_{ii})=S-t>0\] for $0\leq t<a_i^{-1}$. Letting $t\to a_i^{-1}$, we obtain $a_i\geq S^{-1}$.

By the assumption on $\omega$, we can choose $\delta>0$ such that $B=\chi^{-1}\omega-\delta I\in\Gamma_k$ at every point of $M$. Let $f=S_k^{1/k}$. By the concavity and homogeneity of $f$, we have
\[
 Df(A)[B]\geq f(B)-f(A)+Df(A)[A]=f(B)>0.
\]
Since $DF=kDf/f$, it follows that
\[
 F^{i\bar j}(A)\omega_{i\bar j}=DF(A)[B]+\delta\calF\geq\delta\calF.
\]
This completes the proof.
\end{proof}

We will also use the following lemma of Xu \cite{XuGlobal}. For completeness, we give its proof.

\begin{lemma}[\cite{XuGlobal}, Lemma 6.1]\label{lem:conc}
For $A\in\Gamma_k$, $k\geq2$, and any Hermitian matrix $H$,
\begin{equation}\label{eq:conc}
 -D^2F(A)[H,H]\geq\frac{|H|^2}{(\tr A)^2}.
\end{equation}
\end{lemma}
\begin{proof}
By the hyperbolicity of $\sigma_k$ (see \cite{Garding}), there are real numbers $\rho_1,\ldots,\rho_k$ such that
\[
 \frac{\sigma_k(A+tH)}{\sigma_k(A)}=\prod_{j=1}^k(1+t\rho_j).
\]
Differentiating twice at $t=0$, 
\[D\sigma_k(A)[H]=\sigma_k(A)\sum_j \rho_j,\qquad D^2\sigma_k (A)[H,H]=\sigma_k(A)\sum_{i\neq j}\rho_i\rho_j. \]
We get
\[
 q:=-D^2F(A)[H,H]=\frac{-\sigma_k(A)D^2\sigma_k (A)[H,H]+|D\sigma_k(A)[H]|^2}{|\sigma_k(A)|^2}=\sum_j\rho_j^2.
\]
If $r^2q<1$, then $1+t\rho_j>0$ for every $|t|\leq r$ and every $j$. Thus, $A+tH\in\Gamma_k$ for $|t|\leq r$. Lemma~\ref{lem:alg} and the triangle inequality give
\[
 2r|H|\leq |A+rH|+|A-rH|<2\tr A.
\]
If $q>0$, letting $r\to q^{-1/2}$ gives $|H|^2\leq q(\tr A)^2$. If $q=0$, we may take $r\to\infty$ and obtain $H=0$. In both cases, \eqref{eq:conc} holds.
\end{proof}

\subsection{Compactness of the potentials}
\label{subsec:compactness}

For a smooth function $v$, we write
\[
\Delta_\chi v
=\tr_\chi(\sqrt{-1}\partial\bar\partial v)
=\chi^{i\bar j}v_{i\bar j}.
\]
We recall the following standard interpolation inequality.

\begin{lemma}\label{lem:interpolation}
There exists a constant $C$, depending only on $(M,\chi)$,
such that for any smooth real function $v$ on $M$,
\begin{equation}\label{eq:interp}
 \norm{\partial v}_\infty^2\leq C\norm{v}_\infty
 \bigl(\norm{\Delta_\chi v}_\infty+\norm{v}_\infty\bigr).
\end{equation}
\end{lemma}
\begin{proof}
By the local $W^{2,p}$ estimate and Sobolev embedding
(see also \cite[Section 4]{ChuLiu}),
there exist constants $r_0>0$ and $C>0$, depending
only on $(M,\chi)$, such that
\[
\|\partial v\|_{L^\infty}
\leq C\left(
r^{-1}\|v\|_{L^\infty}
+r\|\Delta_\chi v\|_{L^\infty}
\right)
\]
for any $0<r\leq r_0$.

We may assume that $v\not\equiv 0$.
Taking
\[
r=r_0\left(
\frac{\|v\|_{L^\infty}}
{\|\Delta_\chi v\|_{L^\infty}+\|v\|_{L^\infty}}
\right)^{1/2},
\]
we obtain the desired inequality.
\end{proof}

We next use the H\"older estimate of Xu
\cite[Theorem~1.1 and Remark~1.1]{XuHolder}.
Let $\mathcal U_B$ be the family of smooth admissible
solutions of \eqref{eq:ell} as $G$ is smooth and varies with
$\norm{G}_{C^\alpha(M)}\leq B$.

The operator $S_k^{1/k}$ satisfies the determinant
condition in \cite{XuHolder}. Since
\[
 S_k^{1/k}(A_u)=e^{G/k},
 \qquad
 \norm{e^{nG/k}}_{L^{p_0}(M)}\leq C
\]
for any fixed $p_0>1$, applying
\cite[Theorem~1.1]{XuHolder} to $u-1$, we obtain
\begin{equation}\label{eq:potentialholder}
 \sup_{u\in\mathcal U_B}\norm{u}_{C^\mu(M)}\leq C
\end{equation}
for some $\mu\in(0,1)$, where $\mu$ and $C$ depend
only on the fixed data.
By the Arzel\`a--Ascoli theorem, $\mathcal U_B$
is precompact in $C^0(M)$.

\begin{lemma}\label{lem:smallratio}
Let $\{u_j\}\subset\mathcal U_B$ and set
\[
 K_j=1+\max_M\tr A_{u_j},
 \qquad
 P_j=1+\norm{\partial u_j}_\infty^2.
\]
If $K_j\to\infty$, then
\[
 \lim_{j\to\infty}\frac{P_j}{K_j}=0.
\]
\end{lemma}

\begin{proof}
Since
\[
 \Delta_\chi u_j=\tr A_{u_j}-\tr_\chi\omega,
 \qquad \tr A_{u_j}>0,
\]
we have
\[
 \norm{\Delta_\chi u_j}_\infty\leq CK_j.
\]

Fix $0<\varepsilon<1$.
Since $\mathcal U_B$ is precompact in $C^0(M)$,
there exist $w_1,\ldots,w_N\in\mathcal U_B$ such that
\[
 \mathcal U_B\subset
 \bigcup_{l=1}^N B_\varepsilon(w_l),
\]
where $B_\varepsilon(w_l)$ is the open ball in $C^0(M)$.
Thus, for each $j$, there exists an index $l$ such that
\[
 \norm{u_j-w_l}_\infty<\varepsilon.
\]
By Lemma~\ref{lem:interpolation}, we have
\begin{align*}
 P_j
 &\leq 1+2\norm{\partial(u_j-w_l)}_\infty^2
       +2\norm{\partial w_l}_\infty^2\\
&\leq C\norm{u_j-w_l}_\infty\bigl(\norm{\Delta_\chi (u_j-w_l)}_\infty+\norm{u_j-w_l}_\infty\bigr)+2\norm{\partial w_l}_\infty^2+1\\
 &\leq C\varepsilon
 \bigl(
 \norm{\Delta_\chi u_j}_\infty
 +\norm{\Delta_\chi w_l}_\infty
 +\varepsilon
 \bigr)
 +2\norm{\partial w_l}_\infty^2+1\\
 &\leq C\varepsilon K_j+C_\varepsilon,
\end{align*}
where $C$ is independent of $\varepsilon$ and $j$,
and $C_\varepsilon$ depends on the finite family
$\{w_1,\ldots,w_N\}$.

Since $K_j\to\infty$, we obtain
\[
 0\leq\limsup_{j\to\infty}\frac{P_j}{K_j}
 \leq C\varepsilon.
\]
Letting $\varepsilon\to0$, we complete the proof.
\end{proof}

\section{A parabolic estimate in terms of the gradient bound}

In this section, we consider a smooth admissible solution of
\begin{equation}\label{eq:genflow}
 \psi_t=F(A_\psi)-g(t,x)
\end{equation}
on an interval $[0,T]$. Assume that
\begin{equation}\label{eq:flowbounds}
 |\psi|+|\psi_t|\leq B_0,\qquad
 0<f_-\leq S_k(A_\psi)\leq f_+,
 \qquad |\partial\psi|^2\leq4P
\end{equation}
for a constant $P\geq1$. Constants in this section may depend on $B_0,f_-,f_+$ and the fixed geometry, but not on $P$.

Let $L=F^{i\bar j}\partial_i\partial_{\bar j}$ and $D=\partial_t-L$. For a real function $v$, put $|\partial v|_F^2:=F^{i\bar j}v_iv_{\bar j}=\sum_i a_i|v_i|^2$, where the last equality holds in a unitary frame diagonalizing $A_\psi$. We use the Chern connection $\nabla$ of $\chi$. At any point, choose a unitary frame diagonalizing $A_\psi$. In this frame, set
\[
 Q=|\partial\psi|^2,\qquad
 H=\sum_{i,p}a_i\bigl(|\nabla_i\psi_p|^2+|\nabla_{\bar i}\psi_p|^2\bigr),
 \qquad \lambda=\lambda_1(A_\psi)
\]
for $a_i=F^{i\bar i}(A_{\psi})$.

\subsection{Two differential inequalities}

\begin{lemma}\label{lem:diff}
Suppose that $\lambda\geq1$. At a point where the largest eigenvalue is simple, we have
\begin{align}
 D\log\lambda&\leq|\partial \log\lambda|_F^2-\mathcal C
 +C\sum_i a_i|\partial_i\log\lambda|+C\calF
 +C|\partial\bar\partial g|,\label{eq:eigen}\\
 DQ&\leq-cH+C(1+Q)\calF+C\sqrt Q\,|\partial g|,\label{eq:bochner}
\end{align}
where
\[
 \mathcal C=-\lambda^{-1}D^2F(A_\psi)
 [\nabla_1 A_\psi,\nabla_{\bar1} A_\psi]\geq0.
\]
The second derivative is extended complex bilinearly. If the largest eigenvalue has multiplicity, \eqref{eq:eigen} holds at the point for a smooth lower support of $\lambda$, with the same value and the same constant $C$.
\end{lemma}
\begin{proof}
Let $U_{i\bar j}=\omega_{i\bar j}+\psi_{i\bar j}$. We use the calculations in \cite[Section~2.2.1]{PT}.

\step{1}{The estimate of $D\log\lambda$.}
Suppose first that the largest eigenvalue is simple. By the differentiation formula for eigenvalues(see \cite[(2.24)--(2.25)]{PT}), we have
\begin{align*}
 \partial_i\lambda&=\nabla_i U_{1\bar1},\\
 \partial_i\partial_{\bar i}\lambda&=\nabla_i\nabla_{\bar i}U_{1\bar1}
 +\sum_{p>1}\frac{|\nabla_iU_{p\bar1}|^2+|\nabla_{\bar i}U_{p\bar1}|^2}
 {\lambda-\lambda_p}.
\end{align*}
Here, the frame is unitary and its first vector is a unit eigenvector of $\lambda$. Differentiating \eqref{eq:genflow}, we get
\[
 \lambda_t=\sum_i a_i\nabla_1\nabla_{\bar1}U_{i\bar i}
 +D^2F(A_\psi)[\nabla_1 A_\psi,\nabla_{\bar1} A_\psi]-g_{1\bar1}.
\]
Let $T$ be the Chern torsion. Recall that
\[
 \nabla_i\psi_{p\bar q}-\nabla_p\psi_{i\bar q}
 =-T_{ip}^{r}\psi_{r\bar q}.
\]
By this identity and the curvature commutation formula, we have (see \cite[(2.27)--(2.30)]{PT})
\begin{align}
 &\Rea\bigl(\nabla_i\nabla_{\bar i}U_{1\bar1}-\nabla_1\nabla_{\bar1}U_{i\bar i}\bigr)\notag\\
 &\qquad=-2\Rea\sum_p T_{i1}^{p}\nabla_{\bar i}U_{p\bar1}+\mathcal E_i,
 \qquad |\mathcal E_i|\leq C(1+\lambda).
 \label{eq:comm}
\end{align}

For each $p>1$, let $d_p=\lambda-\lambda_p>0$. Completing the square, we have
\begin{align*}
 &\frac{|\nabla_{\bar i}U_{p\bar1}|^2}{d_p}
 -2\Rea\bigl(T_{i1}^{p}\nabla_{\bar i}U_{p\bar1}\bigr)\\
 &\qquad=\frac{|\nabla_{\bar i}U_{p\bar1}-d_p\overline{T_{i1}^{p}}|^2}{d_p}
 -d_p|T_{i1}^{p}|^2\\
 &\qquad\geq-Cd_p.
\end{align*}
By Lemma~\ref{lem:alg}, $0<d_p\leq(n+1)\lambda$. For $p=1$, we use
\[
 -2\Rea\bigl(T_{i1}^{1}\nabla_{\bar i}U_{1\bar1}\bigr)\geq-C|\partial_i\lambda|.
\]

Combining the above inequalities, we obtain
\[
 D\lambda\leq-\lambda\mathcal C+C\sum_i a_i|\partial_i\lambda|
 +C\lambda\calF+|\partial\bar\partial g|.
\]
Since $\lambda\geq1$, we have
\[
 D\log\lambda=\frac{D\lambda}{\lambda}+\frac{|\partial \lambda|_F^2}{\lambda^2}
 \leq-\mathcal C+C\sum_i a_i|\partial_i\log\lambda|+C\calF+C|\partial\bar\partial g|+|\partial \log\lambda|_F^2.
\]
This proves \eqref{eq:eigen}.

\step{2}{The estimate of $DQ$.}
Differentiating the equation once, we have
\[
 (\psi_t)_p=\sum_i a_i\nabla_p U_{i\bar i}-g_p.
\]
Using this identity and the Chern commutation formulas (see \cite[(2.33)--(2.37)]{PT}), we obtain
\begin{align*}
 DQ&=-H-2\Rea\langle\partial\psi,\partial g\rangle_\chi+\mathcal R,\\
 |\mathcal R|&\leq C(1+Q)\calF+C\sqrt Q\sum_{i,p}a_i|\nabla_{\bar i}\psi_p|.
\end{align*}
By the Cauchy--Schwarz inequality,
\[
 C\sqrt Q\sum_{i,p}a_i|\nabla_{\bar i}\psi_p|
 \leq \tfrac12 H+CQ\calF.
\]
Thus, we have
\[
 DQ\leq-\tfrac12 H+C(1+Q)\calF+2\sqrt Q\,|\partial g|.
\]
This proves \eqref{eq:bochner}.

\step{3}{The case of a multiple largest eigenvalue.}
Fix a point $(x_0,t_0)$ where $\lambda\geq1$. Let $e$ be a unit eigenvector of $\lambda$ at this point. Extend $e$ to a smooth unit vector field, independent of time, with $\nabla e(x_0)=0$ and bounded second covariant derivatives at $x_0$. For $0<\varepsilon\leq1$, set
\[
 B_\varepsilon=\varepsilon(I-e\otimes e^*),\qquad
 \widetilde\lambda=\lambda_1(A_\psi-B_\varepsilon).
\]
Then $\widetilde\lambda\leq\lambda$ and $\widetilde\lambda(x_0,t_0)=\lambda(x_0,t_0)$. At $(x_0,t_0)$, the eigenvalues of $A_\psi-B_\varepsilon$ are $\lambda,\lambda_2-\varepsilon,\ldots,\lambda_n-\varepsilon$. In particular, $\widetilde\lambda$ is smooth near this point. This is the standard perturbation argument for the
largest eigenvalue; see
\cite[Proposition~13, Section~4]{Szekelyhidi}
and \cite[Section~2.2]{PT}.
The choice of $B_\varepsilon$ separates the
largest eigenvalue from the remaining eigenvalues. Moreover, at $(x_0,t_0)$, we have
\begin{align*}
 \partial_i\widetilde\lambda&=\nabla_i U_{1\bar1},\\
 \partial_i\partial_{\bar i}\widetilde\lambda
 &=\nabla_i\nabla_{\bar i}U_{1\bar1}
 +\sum_{p>1}\frac{|\nabla_i U_{p\bar1}|^2+|\nabla_{\bar i}U_{p\bar1}|^2}{\lambda-\lambda_p+\varepsilon}
 +O(\varepsilon).
\end{align*}
Here, we used $\nabla B_\varepsilon=0$ and $|\nabla\bar\nabla B_\varepsilon|\leq C\varepsilon$ at $x_0$. Since
\[
 0<\lambda-\lambda_p+\varepsilon\leq(n+2)\lambda,
\]
the argument in Step 1 still gives
\[
 D\log\widetilde\lambda\leq|\partial \log\widetilde\lambda|_F^2-\mathcal C
 +C\sum_i a_i|\partial_i\log\widetilde\lambda|+C\calF+C|\partial\bar\partial g|
\]
at the point. The term $O(\varepsilon)\calF/\lambda$ is bounded by $C\calF$. This proves the lemma.
\end{proof}

\subsection{A weighted largest eigenvalue}

Choose constants $N,D_1,D_2>0$, to be fixed below independently of $P$. Let
\begin{equation}\label{eq:weight}
 \Phi(s)=-\frac1N\log\left(1-\frac{s}{8P}\right),
 \qquad h(s)=D_1 e^{-D_2s},\qquad Z=\lambda e^{\Phi(Q)+h(\psi)}.
\end{equation}
Since $0\leq Q\leq4P$, we have
\[
 0\leq\Phi(Q)\leq\frac{\log 2}{N},\quad
 \frac1{8NP}\leq\Phi'(Q)\leq\frac1{4NP},\quad
 \Phi''=N(\Phi')^2.
\]
Moreover, $h'=-D_2h$ and $h''=D_2|h'|$. By \eqref{eq:alg}, we have
\[
 \lambda\leq\tr A_\psi\leq n\lambda.
\]
Since $|\psi|\leq B_0$ and
$0\leq\Phi(Q)\leq\frac{\log2}{N}$,
the definition of $Z$ gives
\begin{equation}\label{eq:Ztrace}
 C^{-1}\tr A_\psi\leq Z\leq C\tr A_\psi,
\end{equation}
where $C$ is independent of $P$.

\begin{proposition}\label{prop:point}
There exist positive constants $N,D_1,D_2,C_0,C_1,c$, independent of $P$, such that, on the region $\lambda\geq C_0P$,
\begin{equation}\label{eq:point}
 D\log Z\leq-\frac cP\lambda
 +C_1(1+|\partial g|+|\partial\bar\partial g|)
 +C_1|\partial \log Z|_F^2.
\end{equation}
At a multiple eigenvalue, we use the lower support in Lemma~\ref{lem:diff}.
\end{proposition}
\begin{proof}
Put $z=\log Z$ and $\ell=\log\lambda$.

\step{1}{The estimate of $Dz$.}
We may assume $N\geq 1$. By \eqref{eq:bochner}, we have
\begin{align*}
 D\Phi(Q)&=\Phi' DQ-\Phi''|\partial Q|_F^2\\
 &\leq-c\Phi'H+C\Phi'(1+Q)\calF-\Phi''|\partial Q|_F^2+C\Phi'\sqrt Q\,|\partial g|.
\end{align*}
Since $Q\leq4P$ and $P\geq1$, we get
\begin{equation}\label{eq:phi}
 D\Phi(Q)\leq-\frac{c_N}{P}H+C\calF
 -\Phi''|\partial Q|_F^2+C|\partial g|,
\end{equation}
where $c_N>0$ is independent of $P$. Lemma~\ref{lem:alg} gives
\[
 D\psi=\psi_t-k+F^{i\bar j}\omega_{i\bar j}\geq\delta\calF-C.
\]
It follows that
\begin{equation}\label{eq:h}
 Dh(\psi)\leq-\delta|h'|\calF+C|h'|-h''|\partial \psi|_F^2.
\end{equation}
Combining \eqref{eq:eigen}, \eqref{eq:phi} and \eqref{eq:h}, and setting $R_g=1+|\partial g|+|\partial\bar\partial g|$, we obtain
\begin{align}
 Dz\leq{}&-\mathcal C+|\partial \ell|_F^2+C\sum_i a_i|\ell_i|
 -\frac{c_N}{P}H-\Phi''|\partial Q|_F^2-h''|\partial \psi|_F^2\notag\\
 &+(C-\delta|h'|)\calF+C|h'|+CR_g.\label{eq:comb}
\end{align}
\step{2}{The estimate of $-\mathcal C+|\partial \ell|_F^2$.}
Fix $0<\theta<1/4$. We consider two cases. In both cases, we use
\begin{equation}\label{eq:ellgradient}
 \ell_i=z_i-\Phi'Q_i-h'\psi_i.
\end{equation}

\proofcase{1}{$\lambda_n\leq-\theta\lambda$.} Since $a_n\geq\calF/n$, for $\lambda$ sufficiently large (depending on $\theta$ and $\omega$),
\begin{equation}\label{eq:case1H}
 H\geq a_n|\lambda_n-\omega_{n\bar n}|^2\geq c_\theta\lambda^2\calF.
\end{equation}
By \eqref{eq:ellgradient} and $Q\leq4P$, we have
\begin{equation}\label{eq:case1}
 |\partial \ell|_F^2\leq3|\partial z|_F^2+3(\Phi')^2|\partial Q|_F^2+C_h P\calF,
\end{equation}
where $C_h$ depends on $h$ on $[-B_0,B_0]$. By \eqref{eq:case1H}, if $\lambda\geq C_0P$ and $C_0$ is sufficiently large, then
\[
 C_hP\calF\leq\frac{c_N}{4P}H.
\]
Since $\mathcal C\geq0$, we obtain
\begin{equation}\label{eq:case1result}
 -\mathcal C+|\partial \ell|_F^2\leq3|\partial z|_F^2+3(\Phi')^2|\partial Q|_F^2+\frac{c_N}{4P}H.
\end{equation}

\proofcase{2}{$\lambda_n>-\theta\lambda$.}
Set
\[
 I=\{i:a_i\geq\theta^{-1}a_1\},\qquad
 |\partial v|_{F,I}^2=\sum_{i\in I}a_i|v_i|^2.
\]
If $\lambda_i=\lambda$, then $a_i=a_1$, so $i\notin I$. Thus, for $i\in I$, we have
\[
 0<\lambda-\lambda_i\leq(1+\theta)\lambda,\qquad
 a_i-a_1\geq(1-\theta)a_i.
\]
It follows that
\[
 \frac{a_i-a_1}{\lambda(\lambda-\lambda_i)}
 \geq\frac{1-\theta}{1+\theta}\frac{a_i}{\lambda^2}
 \geq(1-2\theta)\frac{a_i}{\lambda^2}.
\]
By the spectral second derivative formula and concavity of $F$,
\begin{align*}
 \mathcal C&\geq\frac1\lambda\sum_{i\in I}
 \frac{a_i-a_1}{\lambda-\lambda_i}|\nabla_1U_{i\bar1}|^2\\
 &\geq\frac{1-2\theta}{\lambda^2}\sum_{i\in I}a_i|\nabla_1U_{i\bar1}|^2.
\end{align*}
Here, we used the concavity of $F$ to discard the other terms of $\mathcal C$. By the torsion commutation formula,
\[
 \nabla_1U_{i\bar1}=\nabla_iU_{1\bar1}+O(1+\lambda).
\]
Since $\lambda\geq1$, we have
\[
 \lambda^{-1}\nabla_1 U_{i\bar1}=\ell_i+R_i,\qquad |R_i|\leq C,
\]
where $C$ is independent of $\theta$ and $P$. Thus,
\begin{align*}
 \mathcal C&\geq(1-2\theta)\sum_{i\in I}a_i|\ell_i+R_i|^2\\
 &\geq(1-2\theta)\sum_{i\in I}a_i(|\ell_i|^2-2|\ell_i||R_i|)\\
 &\geq(1-2\theta)|\partial \ell|_{F,I}^2-C\sum_{i\in I}a_i|\ell_i|.
\end{align*}
Consequently,
\begin{equation}\label{eq:case2}
 -\mathcal C+|\partial \ell|_F^2
 \leq2\theta|\partial \ell|_{F,I}^2+|\partial \ell|_{F,I^c}^2+C\sum_i a_i|\ell_i|.
\end{equation}
Note that $C$ in \eqref{eq:case2} is independent of $\theta$. By \eqref{eq:ellgradient}, we have
\begin{align}
 2\theta|\partial \ell|_{F,I}^2&\leq6\theta|\partial z|_F^2
 +6\theta(\Phi')^2|\partial Q|_F^2+6\theta(h')^2|\partial \psi|_F^2,\label{eq:I}\\
 |\partial \ell|_{F,I^c}^2&\leq3|\partial z|_F^2+3(\Phi')^2|\partial Q|_F^2+C_{h,\theta}Pa_1.\label{eq:Ic}
\end{align}
Here, we used $Q\leq4P$ and $a_i<\theta^{-1}a_1$ on $I^c$. Since
\begin{equation}\label{eq:H1}
 H\geq a_1|\lambda-\omega_{1\bar1}|^2\geq\tfrac14a_1\lambda^2
\end{equation}
for sufficiently large $\lambda$, we have
\[
 C_{h,\theta}Pa_1\leq\frac{c_N}{4P}H
\]
if $\lambda\geq C_0P$ and $C_0$ is sufficiently large. Combining \eqref{eq:case2}--\eqref{eq:Ic}, we obtain
\begin{equation}\label{eq:case2result}
 \begin{split}
 -\mathcal C+|\partial \ell|_F^2\leq{}& (3+6\theta)|\partial z|_F^2+(3+6\theta)(\Phi')^2|\partial Q|_F^2\\
 &+6\theta(h')^2|\partial \psi|_F^2+\frac{c_N}{4P}H+C\sum_i a_i|\ell_i|.
 \end{split}
\end{equation}

\step{3}{The estimate of $C\sum_i a_i|\ell_i|$ and the choice of constants.}
In both cases, the coefficient of $\sum_i a_i|\ell_i|$ is independent of $\theta$. By \eqref{eq:ellgradient} and the Cauchy--Schwarz inequality, we have
\begin{align*}
 C\sum_i a_i|\ell_i|
 &\leq C|\partial z|_F^2+C\calF
 +\tfrac14\Phi''|\partial Q|_F^2+C\calF/N\\
 &\quad+\tfrac14 h''|\partial \psi|_F^2+\frac{C}{D_2}|h'|\calF.
\end{align*}
Here, we used $\Phi''=N(\Phi')^2$ and $(h')^2/h''=|h'|/D_2$.

Combining \eqref{eq:comb}, \eqref{eq:case1result}, \eqref{eq:case2result} and the above inequality, we obtain in both cases
\begin{align*}
 Dz\leq{}&-\frac{3c_N}{4P}H+C|\partial z|_F^2
 +\left(3+6\theta-\frac{3N}{4}\right)(\Phi')^2|\partial Q|_F^2\\
 &+\left(6\theta(h')^2-\tfrac34h''\right)|\partial \psi|_F^2
 +\left(C-\left(\delta-\frac C{D_2}\right)|h'|\right)\calF\\
 &+C|h'|+CR_g.
\end{align*}
Here, the constants multiplying $\calF$ are independent of $h$ and $\theta$ (they may depend on $N$). We now choose the constants in the order $N,D_2,D_1,\theta,C_0$:
\begin{enumerate}
 \item Take $N$ large enough that $3+6\theta-3N/4\leq0$ for every $0<\theta<1/4$.
 \item Take $D_2$ large enough that $C/D_2\leq\delta/4$.
 \item Take $D_1$ large enough that $C\leq(\delta/2)\min_{[-B_0,B_0]}|h'|$.
 \item With $h$ fixed, take $\theta>0$ small enough that $6\theta(h')^2\leq h''/4$ on $[-B_0,B_0]$.
 \item Finally, choose $C_0$ so that the estimates of $C_hP\calF$ in Case 1 and $C_{h,\theta}Pa_1$ in Case 2 hold whenever $\lambda\geq C_0P$.
\end{enumerate}
All these constants are independent of $P$. Since $R_g\geq1$ and $|h'|$ is bounded, we obtain
\[
 Dz\leq-\frac cP H+CR_g+C|\partial z|_F^2.
\]
In addition, by \eqref{eq:H1} and Lemma~\ref{lem:alg},
\[
 H\geq\tfrac14 a_1\lambda^2\geq\frac{\lambda}{4n}.
\]
This proves \eqref{eq:point}. At a multiple largest eigenvalue, we use the support $\widetilde\lambda$ in Step 3 of the proof of Lemma~\ref{lem:diff}. Since its first derivatives agree with $\nabla U_{1\bar1}$ at the point, all the above estimates remain valid there. This completes the proof.
\end{proof}

\section{The short-time deformation}

In this section, let $u$ be a smooth solution of
\eqref{eq:ell}. We consider the auxiliary parabolic system
\begin{equation}\label{eq:flow}
\begin{cases}
 \displaystyle\frac{\partial\psi}{\partial t}
 =F(A_\psi)-g,\\[6pt]
 \displaystyle\frac{\partial g}{\partial t}
 =\Delta_\chi g,\\
 \psi(0)=u,\qquad g(0)=G.
\end{cases}
\end{equation}
Here, $\Delta_\chi$ is the fixed Chern Laplacian
defined in Section~2. Since $u$ is smooth and admissible, \eqref{eq:flow} has a smooth admissible solution on a short time interval. Let
\[
 a=1+\alpha/2,\qquad \rho(t)=1+t^{\alpha/2-1}\quad(0<t\leq1).
\]
The standard heat estimates on the fixed compact manifold give
\begin{equation}\label{eq:heat}
 \begin{split}
 \norm{g(t)-G}_\infty&\leq Ct^{\alpha/2},\\
 \norm{\partial g(t)}_\infty&\leq Ct^{(\alpha-1)/2},\\
 \norm{\partial\bar\partial g(t)}_\infty+\norm{g_t(t)}_\infty
 &\leq Ct^{\alpha/2-1}.
 \end{split}
\end{equation}
Let $v=\psi_t$. By differentiating \eqref{eq:flow} with respect to $t$, we get
\[
 Dv=-g_t,\qquad v(0)=0.
\]
By the maximum principle and \eqref{eq:heat},
\[
 \norm{v(t)}_\infty\leq\int_0^t\norm{g_s(s)}_\infty\,ds\leq Ct^{\alpha/2}.
\]
Integrating again, we obtain the following estimates:
\begin{equation}\label{eq:speed}
 \norm{v(t)}_\infty\leq Ct^{\alpha/2},\qquad
 \norm{\psi(t)-u}_\infty\leq Ct^a.
\end{equation}
By \eqref{eq:potentialholder}, \eqref{eq:speed} and $F(A_\psi)=g+v$, we have
\[
 |\psi|+|\psi_t|\leq C,\qquad C^{-1}\leq S_k(A_\psi)\leq C
\]
as long as the solution exists and $0\leq t\leq1$.

Put
\[
 K=1+\max_M\tr A_u,\qquad P=1+\norm{\partial u}_\infty^2,\qquad r=P/K.
\]
We prove the following proposition. All constants in the proposition are independent of $K$ and $P$.

\begin{proposition}\label{prop:short}
Fix $\nu$ with $a^{-1}<\nu<1$. There exists $r_0>0$ such that, if $r\leq r_0$, the flow \eqref{eq:flow} exists on $[0,T]$, where $T=r^\nu$. On this interval,
\begin{equation}\label{eq:short}
 \norm{\partial\psi(t)}_\infty^2\leq4P,\qquad
 \max_M\tr A_\psi(t)\leq CK,\qquad
 \max_M\tr A_\psi(t)\leq CP(1+t^{-1})\quad(t>0).
\end{equation}
In particular,
\begin{equation}\label{eq:decay}
 \frac{\max_M\tr A_\psi(T)}{K}\leq C(r+r^{1-\nu}).
\end{equation}
\end{proposition}
\begin{proof}
\step{1}{The trace estimates under the gradient assumption.}
Suppose that $|\partial\psi|^2\leq4P$ on the time interval under consideration. We apply Proposition~\ref{prop:point} with this fixed $P$. Let $m(t)=\max_M Z(t)$. Choose $C_*>0$ so that
\[
 Z>C_*P\ \Longrightarrow\ \lambda>C_0P.
\]
At a spatial maximum of $Z$ with $m(t)>C_*P$, if $Z$ is smooth there, we have $|\partial \log Z|_F^2=0$. By \eqref{eq:point} and \eqref{eq:Ztrace},
\begin{equation}\label{eq:ode}
 m'(t)\leq C\rho(t)m(t)-\frac cP m(t)^2
\end{equation}
whenever $m$ is differentiable. To see this at a multiple largest eigenvalue, let $\widetilde Z$ be the lower support at a maximizing point $(x_0,t_0)$. At $t=t_0$, $\widetilde Z$ has a local maximum at $x_0$. Moreover, $\widetilde Z(x_0,t)\leq m(t)$ with equality at $t=t_0$. Thus, $\partial_t\widetilde Z(x_0,t_0)=m'(t_0)$ at a differentiability time. Since $m$ is locally Lipschitz, \eqref{eq:ode} holds almost everywhere on $\{m>C_*P\}$.

Let
\[
 A(t)=C\int_0^t\rho(s)\,ds,\qquad w(t)=e^{-A(t)}m(t).
\]
By \eqref{eq:ode},
\[
 w'(t)\leq-\frac cP e^{A(t)}w(t)^2\leq-\frac cP w(t)^2
 \quad\text{on }\{m>C_*P\}.
\]
Let $(t_0,t_1)$ be a connected component of this set.

\proofcase{1}{$t_0=0$.}
Integrating the last inequality gives
\[
 w(t)\leq\frac{m(0)}{1+cm(0)t/P}\leq\min\left\{m(0),\frac P{ct}\right\}.
\]

\proofcase{2}{$t_0>0$.}
By continuity, $m(t_0)=C_*P$. Since $w$ is decreasing on $(t_0,t_1)$, we have
\[
 w(t)\leq e^{-A(t_0)}C_*P\leq C_*P.
\]

Since $A(t)\leq C$ for $0\leq t\leq1$, the above two cases give, on the whole time interval,
\begin{equation}\label{eq:m}
 \widehat m(t):=\max\{m(t),C_*P\}\leq C\max\{m(0),P\},\qquad
 \widehat m(t)\leq CP(1+t^{-1}).
\end{equation}
By \eqref{eq:Ztrace}, $m(0)\leq CK$. Since $r\leq1$, we have $P\leq K$. Hence,
\begin{equation}\label{eq:tracepropagation}
 \max_M\tr A_\psi(t)\leq CK,\qquad
 \max_M\tr A_\psi(t)\leq CP(1+t^{-1}).
\end{equation}

\step{2}{The gradient estimate up to time $T=r^\nu$.}
By \eqref{eq:speed} and \eqref{eq:tracepropagation},
\[
 \norm{\psi(t)-u}_\infty\leq Ct^a,\qquad
 \norm{\Delta_\chi(\psi(t)-u)}_\infty\leq CK.
\]
Applying Lemma~\ref{lem:interpolation}, we obtain
\begin{equation}\label{eq:gradientdiff}
 \norm{\partial\psi(t)-\partial u}_\infty^2\leq CKt^a.
\end{equation}
For $t\leq T$, we have
\[
 \frac{Kt^a}{P}\leq\frac{T^a}{r}=r^{a\nu-1}.
\]
Since $a\nu>1$, we may choose $r_0$ sufficiently small that $Cr_0^{(a\nu-1)/2}<1/2$. For $r\leq r_0$, it follows that
\begin{align*}
 \norm{\partial\psi(t)}_\infty
 &\leq\norm{\partial u}_\infty+C\sqrt K\,t^{a/2}\\
 &\leq\sqrt P\bigl(1+Cr^{(a\nu-1)/2}\bigr)\leq\tfrac32\sqrt P.
\end{align*}
Since $\norm{\partial u}_\infty<2\sqrt P$, the gradient cannot reach $2\sqrt P$ before $T$. Thus, the estimates in Step 1 hold for $0\leq t\leq T$ as long as the solution exists.

\step{3}{Existence on $[0,T]$.}
Suppose that the maximal existence time $t_*$ satisfies $0<t_*\leq T$. By Steps 1 and 2, for $0\leq t<t_*$, we have
\[
 |A_\psi|\leq\tr A_\psi\leq CK,\qquad S_k(A_\psi)\geq c>0.
\]
Thus, $A_\psi$ stays in a compact subset of $\Gamma_k$, which may depend on $K$. In particular, the equation is uniformly parabolic for this solution. On $[t_*/2,t_*)$, all derivatives of $g(t,x)=P_tG$ are bounded for the fixed smooth data. By the parabolic Evans--Krylov and Schauder estimates, $\psi$ has the higher-order bounds needed to extend the solution beyond $t_*$. We use the argument in \cite[Section~2.4]{PT} with the smooth time-dependent term $g(t,x)$. The constants in these higher-order estimates may depend on the individual initial data. This contradicts the maximality of $t_*$. Hence, the flow exists on $[0,T]$ and satisfies \eqref{eq:short}.

Finally, by \eqref{eq:tracepropagation} at $t=T$, we have
\[
 K^{-1}\max_M\tr A_\psi(T)\leq C\frac PK(1+T^{-1})=C(r+r^{1-\nu}).
\]
This completes the proof.
\end{proof}

\section{A dyadic comparison and the second-order estimate}

In this section, we prove the second-order estimate for solutions of \eqref{eq:ell}. First, under the assumptions of Proposition~\ref{prop:short}, we compare the weighted largest eigenvalue at times $t$ and $2t$. All constants below are independent of $K$ and $P$ when $r\leq r_0$.

Choose an integer $p>C_1+1$, where $C_1$ is the coefficient of the last term in \eqref{eq:point}, and set
\begin{equation}\label{eq:Y}
 Y=\left(\frac ZK\right)^p,\qquad
 m_Y(t)=\max_M Y(t),\qquad
 M_Y(t)=\max\left\{m_Y(t),\left(\frac{C_*P}{K}\right)^p\right\}.
\end{equation}
Here, $p$ is independent of $K$ and $P$. By \eqref{eq:Ztrace} and \eqref{eq:short}, $0<Y\leq C$. By Proposition~\ref{prop:point}, for $Z>C_*P$, we have
\begin{align*}
 DY&=pY D\log Z-p^2Y|\partial \log Z|_F^2\\
 &\leq Cp\rho(t)Y-p(p-C_1)Y|\partial \log Z|_F^2\leq C\rho(t).
\end{align*}
Thus,
\begin{equation}\label{eq:DY}
 DY\leq C\rho(t)\qquad\text{on }\{Z>C_*P\}.
\end{equation}
If the largest eigenvalue is multiple, the same inequality holds at the point for the lower support $\widetilde Y=(\widetilde Z/K)^p$.

\begin{lemma}\label{lem:dyadic}
For $0<2t\leq T$,
\begin{equation}\label{eq:dyadic}
 M_Y(t)\leq M_Y(2t)+C\left(t^{\alpha/6}+t^a+r^{-1/2}t^{a/2}\right).
\end{equation}
\end{lemma}
\begin{proof}
\step{1}{The difference of the weights at two times.}
For $t/2\leq s\leq t$, set
\[
 w(s,x)=\psi(s,x)-\psi(2t,x),\qquad
 \varphi=\Phi(|\partial\psi|^2)+h(\psi).
\]
By \eqref{eq:speed} and \eqref{eq:short},
\begin{equation}\label{eq:w}
 \norm{w(s)}_\infty\leq Ct^a,\qquad
 \norm{\Delta_\chi w(s)}_\infty\leq CK.
\end{equation}
By Lemma~\ref{lem:interpolation},
\[
 \norm{\partial w(s)}_\infty\leq C\sqrt K\,t^{a/2}.
\]
Since $|\Phi'|\leq C/P$ and $|\partial\psi|\leq2\sqrt P$, we have
\begin{align*}
 |\Phi(Q(s))-\Phi(Q(2t))|
 &\leq\frac C P\bigl(|\partial\psi(s)|+|\partial\psi(2t)|\bigr)|\partial w|\\
 &\leq C\sqrt{K/P}\,t^{a/2}.
\end{align*}
Also, $|h(\psi(s))-h(\psi(2t))|\leq C|w|\leq Ct^a$. Hence,
\begin{equation}\label{eq:weightdiff}
 \norm{\varphi(s)-\varphi(2t)}_\infty\leq C\eta(t),\qquad
 \eta(t)=t^a+r^{-1/2}t^{a/2}.
\end{equation}

\step{2}{A differential inequality for $w$.}
Write $A=A_{\psi(s)}$, $B=A_{\psi(2t)}$ and $A_\theta=A+\theta(B-A)$ for $0\leq\theta\leq1$. By the convexity of $\Gamma_k$ and \eqref{eq:short},
\[
 A_\theta\in\Gamma_k,\qquad \tr A_\theta\leq CK.
\]
By Lemma~\ref{lem:conc} and Taylor's formula, we have
\begin{equation}\label{eq:Taylor}
 \begin{split}
 F(A)+DF(A)[B-A]-F(B)
 &=-\int_0^1(1-\theta)D^2F(A_\theta)[B-A,B-A]d\theta\\
 &\geq\frac c{K^2}|A-B|^2.
 \end{split}
\end{equation}
Since $Lw=DF(A)[A-B]$, we have, by the flow equation,
\begin{align*}
 Dw&=F(A)+DF(A)[B-A]-F(B)+F(B)-g(s)\\
 &\geq\frac c{K^2}|A-B|^2-Ct^{\alpha/2}.
\end{align*}
In the last step, we used $F(B)=\psi_t(2t)+g(2t)$ and \eqref{eq:heat}--\eqref{eq:speed}. Hence,
\begin{equation}\label{eq:Dw}
 Dw\geq\frac c{K^2}|A-B|^2-Ct^{\alpha/2}.
\end{equation}

\step{3}{The estimate of the positive part of $Y(s)-M_Y(2t)$.}
Recall that $Y=K^{-p}\lambda^pe^{p\varphi}$. Since $\lambda\leq CK$ and $|\varphi|\leq C$, we have
\begin{align}
 |Y(s,x)-Y(2t,x)|
 &\leq C\left(K^{-1}|\lambda_1(A)-\lambda_1(B)|+|\varphi(s,x)-\varphi(2t,x)|\right)\notag\\
 &\leq C\left(K^{-1}|A-B|+\eta(t)\right).\label{eq:Ydiff}
\end{align}
where we used the Lipschitz estimate for the largest eigenvalue and \eqref{eq:weightdiff}.
Take a fixed constant $C_2$ greater than the coefficient of $\eta(t)$ here and put
\[
 E(s,x)=\pos{Y(s,x)-M_Y(2t)-C_2\eta(t)}.
\]
Since $M_Y(2t)\geq(C_*P/K)^p$, we have
\[
 E>0\ \Longrightarrow\ Y>(C_*P/K)^p\ \Longrightarrow\ Z>C_*P.
\]
By \eqref{eq:Ydiff}, $E\leq CK^{-1}|A-B|$. Thus, \eqref{eq:Dw} gives
\begin{equation}\label{eq:Dw2}
 Dw\geq cE^2-Ct^{\alpha/2}.
\end{equation}

\step{4}{The maximum principle.}
Consider the auxiliary function
\begin{equation}\label{eq:aux}
 \mathcal Q=(s-t/2)E^3-C_3 w
\end{equation}
where $C_3>0$ will be chosen below. Suppose first that $E>0$ and the largest eigenvalue is simple. By \eqref{eq:DY}, $DE\leq C\rho(s)$. Since $E\leq C$ and $t\rho(s)\leq C$ for $t/2\leq s\leq t$, we have
\begin{align*}
 D\bigl((s-t/2)E^3\bigr)
 &= E^3+3(s-t/2)E^2 DE-6(s-t/2)E|\partial E|_F^2\\
 &\leq CE^2.
\end{align*}
Combining with \eqref{eq:Dw2}, we get
\[
 D\mathcal Q\leq (C-cC_3)E^2+CC_3t^{\alpha/2}.
\]
Taking $C_3$ sufficiently large, we obtain
\begin{equation}\label{eq:Daux}
 D\mathcal Q\leq Ct^{\alpha/2}.
\end{equation}

Let $(x_0,s_0)$ be a maximum point of
\[
 \mathcal Q-C_4t^{\alpha/2}(s-t/2)
\]
on $M\times[t/2,t]$, where $C_4$ is greater than the constant in \eqref{eq:Daux}. Suppose that $s_0>t/2$. We consider two cases.

\proofcase{1}{$E(x_0,s_0)>0$.}
At a multiple largest eigenvalue, replace $Y$ by its smooth lower support $\widetilde Y$. Set $\widetilde E=(\widetilde Y-M_Y(2t)-C_2\eta(t))_+$ and $\widetilde{\mathcal Q}=(s-t/2)\widetilde E^3-C_3w$. Since $\widetilde Y\leq Y$, we have
\[
 \widetilde{\mathcal Q}\leq\mathcal Q,\qquad
 \widetilde{\mathcal Q}(x_0,s_0)=\mathcal Q(x_0,s_0).
\]
Near the point, $\widetilde E>0$. Applying \eqref{eq:DY} to the support, we obtain \eqref{eq:Daux} for $\widetilde{\mathcal Q}$ at $(x_0,s_0)$. By the maximum principle at this point,
\[
 0\leq D\widetilde{\mathcal Q}-C_4t^{\alpha/2}
 \leq(C-C_4)t^{\alpha/2}<0,
\]
a contradiction. If the largest eigenvalue is simple, we use $\widetilde{\mathcal Q}=\mathcal Q$ and get the same contradiction.

\proofcase{2}{$E(x_0,s_0)=0$.}
In this case, $-C_3w$ is a smooth lower support of $\mathcal Q$ at $(x_0,s_0)$. By \eqref{eq:Dw2},
\[
 0\leq-C_3Dw-C_4t^{\alpha/2}\leq(C-C_4)t^{\alpha/2}<0,
\]
a contradiction.

Thus, $s_0=t/2$. It follows that
\[
 \max_M\mathcal Q(t)\leq\max_M\mathcal Q(t/2)+Ct^{1+\alpha/2}.
\]
At $s=t/2$, $\mathcal Q=-C_3 w$. By \eqref{eq:w} and the preceding maximum principle estimate,
\[
 \max_M\mathcal Q(t)\leq Ct^a+Ct^{1+\alpha/2}\leq Ct^a.
\]
By the definition of $\mathcal Q$ and \eqref{eq:w}, we have
\[
 \frac t2 E(t,x)^3\leq\mathcal Q(t,x)+C_3|w(t,x)|\leq Ct^a.
\]
It follows that $\max_M E(t)\leq Ct^{(a-1)/3}=Ct^{\alpha/6}$. Hence,
\[
 m_Y(t)\leq M_Y(2t)+C\eta(t)+Ct^{\alpha/6}.
\]
Since $M_Y(2t)\geq(C_*P/K)^p$, we obtain \eqref{eq:dyadic}.
\end{proof}

\begin{proposition}\label{prop:laplacian}
Every smooth admissible solution of \eqref{eq:ell} satisfies
\begin{equation}\label{eq:C2}
 \max_M\tr A_u\leq C,
 \qquad \norm{\partial\bar\partial u}_\infty\leq C.
\end{equation}
\end{proposition}
\begin{proof}
By Lemma~\ref{lem:alg}, it suffices to prove the trace estimate. Suppose that the trace estimate does not hold.
Then there exists a sequence $\{u_j\}\subset\mathcal U_B$,
where $\mathcal U_B$ is defined in
Section~\ref{subsec:compactness}, such that
\[
 K_j=1+\max_M\tr A_{u_j}\longrightarrow\infty.
\]
Set
\[
 P_j=1+\norm{\partial u_j}_\infty^2.
\]
By Lemma~\ref{lem:smallratio}, we have
\[
 \frac{P_j}{K_j}\longrightarrow0.
\] Fix $a^{-1}<\nu<1$ and let $T_j=r_j^\nu$. For sufficiently large $j$, Proposition~\ref{prop:short} gives a solution $\psi_j$ of \eqref{eq:flow} on $[0,T_j]$.

For each fixed $j$, let $t_l=2^{-l}T_j$ for $l=0,1,\ldots$. By Lemma~\ref{lem:dyadic},
\begin{align*}
 M_{Y_j}(t_m)&\leq M_{Y_j}(T_j)+C\sum_{l=1}^m\left(t_l^{\alpha/6}+t_l^a+r_j^{-1/2}t_l^{a/2}\right)\\
 &\leq M_{Y_j}(T_j)+C\left(T_j^{\alpha/6}+T_j^a+r_j^{-1/2}T_j^{a/2}\right).
\end{align*}
Letting $m\to\infty$ and using the continuity of $\psi_j$ at $t=0$, we obtain
\begin{equation}\label{eq:sum}
 M_{Y_j}(0)\leq M_{Y_j}(T_j)+C\left(T_j^{\alpha/6}+T_j^a+r_j^{-1/2}T_j^{a/2}\right).
\end{equation}
By \eqref{eq:Ztrace}, \eqref{eq:Y} and \eqref{eq:decay},
\[
 M_{Y_j}(T_j)\leq C(r_j+r_j^{1-\nu})^p\longrightarrow0.
\]
Moreover, since $\alpha>0$ and $a\nu>1$, we have
\[
 T_j^{\alpha/6}=r_j^{\nu\alpha/6}\to0,\quad T_j^a=r_j^{a\nu}\to0,\quad
 r_j^{-1/2}T_j^{a/2}=r_j^{(a\nu-1)/2}\to0.
\]
By \eqref{eq:sum}, it follows that $M_{Y_j}(0)\to0$. On the other hand, by \eqref{eq:Ztrace}, $Z_j(0)\geq c\tr A_{u_j}$. Thus,
\[
 M_{Y_j}(0)\geq c\left(\frac{K_j-1}{K_j}\right)^p,
\]
which contradicts $M_{Y_j}(0)\to0$. This proves the first estimate in \eqref{eq:C2}. By Lemma~\ref{lem:alg},
\[
 |\partial\bar\partial u|\leq|A_u|+C\leq\tr A_u+C\leq C.
\]
The proof is complete.
\end{proof}

\section{Proof of Theorem~\ref{thm:main}}

We first assume that $2\leq k\leq n$.

\step{1}{The $C^{2,\alpha}$ estimate.}
Let $(u,b)$ be a smooth solution of \eqref{eq:main}. By \eqref{eq:b}, \eqref{eq:potentialholder} and Proposition~\ref{prop:laplacian}, we have
\[
 |b|+\norm{u}_\infty+\norm{\Delta_\chi u}_\infty\leq C.
\]
Moreover,
\[
 |A_u|\leq C,\qquad S_k(A_u)=e^{G+b}\geq C^{-1}.
\]
Thus, the range of $A_u$ is contained in a compact subset of $\Gamma_k$ depending only on the data in \eqref{eq:main-est}. In particular, the equation is uniformly elliptic on this range.

By \cite{TWWY}, we obtain $\norm{u}_{C^{2,\beta}(M)}\leq C$ for some $0<\beta<1$. To obtain the exponent $\alpha$, we apply \cite[Theorems~1.1 and~2.2]{Chu}. Indeed, we have
\[
 \norm{e^{G+b}}_{C^\alpha(M)}\leq C,
\]
and both $\chi$ and $\omega$ are smooth. The moduli of continuity of the first derivatives of $F$ on a fixed compact admissible neighborhood of the range of $A_u$ are bounded by the same data. Taking $\alpha_0=\beta_0=\alpha$ in Chu's theorem, we obtain
\[
 \norm{u}_{C^{2,\alpha}(M)}+|b|\leq C.
\]
This proves \eqref{eq:main-est} for smooth solutions.

\step{2}{Existence.}
For smooth $G$, we use \cite[Theorem~1]{PT}. For any $\lambda\in\Gamma_k$ and any coordinate vector $e_i$, we have
\[
 \sigma_k(\lambda+te_i)=\sigma_k(\lambda)+t\sigma_{k-1}(\lambda|i)\longrightarrow\infty
 \qquad (t\to\infty).
\]
Thus, $F=\log S_k$ is in the unbounded case of \cite{PT}. The initial function $0$ is admissible, since $\lambda_\chi(\omega)\in\Gamma_k$. Hence, there is a smooth normalized solution of \eqref{eq:main}.

For $G\in C^\alpha(M)$, choose $G_j\in C^\infty(M)$ such that
\[
 G_j\to G\ \text{in } C^0(M),\qquad \norm{G_j}_{C^\alpha(M)}\leq C.
\]
Let $(u_j,b_j)$ be the corresponding smooth normalized solutions. By Step 1,
\[
 \norm{u_j}_{C^{2,\alpha}(M)}+|b_j|\leq C.
\]
Passing to a subsequence, we obtain
\[
 u_j\to u\ \text{in }C^{2,\alpha'}(M),\qquad b_j\to b,
\]
where $0<\alpha'<\alpha$. The uniform H\"older bound passes to the limit, so $u\in C^{2,\alpha}(M)$ and \eqref{eq:main-est} holds. Moreover,
\[
 A_u\in\overline{\Gamma}_k,\qquad S_k(A_u)=e^{G+b}>0.
\]
Since $S_k=0$ on $\partial\Gamma_k$, we have $A_u\in\Gamma_k$. Also, $\sup_Mu=0$ by uniform convergence. Therefore, $(u,b)$ is a solution of \eqref{eq:main}.

\step{3}{Uniqueness.}
Suppose that $(\widetilde u,\widetilde b)$ is another solution of \eqref{eq:main}. At a maximum point and a minimum point of $u-\widetilde u$, respectively, we obtain $b\leq\widetilde b$ and $b\geq\widetilde b$. Thus, $b=\widetilde b$. Let $w=u-\widetilde u$ and set $A_s=(1-s)A_{\widetilde u}+sA_u$. By the convexity of $\Gamma_k$, we have $A_s\in\Gamma_k$ for $0\leq s\leq1$. It follows that
\[
 0=F(A_u)-F(A_{\widetilde u})=\left(\int_0^1F^{i\bar j}(A_s)\,ds\right)w_{i\bar j}.
\]
The coefficients are continuous and positive definite. By the strong maximum principle, $w$ is constant. Since $\sup_Mu=\sup_M\widetilde u=0$, we get $u=\widetilde u$.

\step{4}{The case $k=1$.}
When $k=1$, equation \eqref{eq:main} becomes
\begin{equation}\label{eq:linearcase}
 \Delta_\chi u=ne^{G+b}-\tr_\chi\omega.
\end{equation}
The kernel of $\Delta_\chi$ consists of the constants. Let $\vartheta>0$ be a smooth function spanning the kernel of its adjoint with respect to $\chi^n$. Such a function can also be obtained from the Gauduchon representative of the conformal class of $\chi$. By the Fredholm alternative, \eqref{eq:linearcase} is solvable if and only if
\[
 \int_M\vartheta(ne^{G+b}-\tr_\chi\omega)\chi^n=0.
\]
Since $\tr_\chi\omega>0$, the constant $b$ is uniquely determined by
\[
 e^b=\frac{\int_M\vartheta\tr_\chi\omega\,\chi^n}{n\int_M\vartheta e^G\chi^n}>0.
\]
It follows that $|b|\leq C$ and $\norm{ne^{G+b}-\tr_\chi\omega}_{C^\alpha(M)}\leq C$. By the linear Schauder estimate and the normalization $\sup_Mu=0$, the solution is unique and satisfies \eqref{eq:main-est}. Its strict $1$-admissibility follows from \eqref{eq:linearcase}. This completes the proof of Theorem~\ref{thm:main}.\qed

\end{document}